\documentclass[11pt,a4paper]{article}
\usepackage[T1]{fontenc}
\usepackage{lmodern}
\usepackage{amsmath,amssymb,amsthm}
\usepackage[margin=2.7cm]{geometry}
\usepackage[hidelinks]{hyperref}
\hypersetup{pdftitle={Local Times of Optional Semimartingales},
  pdfauthor={Siham Bouhadou},
  pdfkeywords={Local times, optional semimartingales, Tanaka formula}}
\newtheorem{theorem}{Theorem}
\newtheorem{remark}{Remark}
\newtheorem{proposition}{Proposition}
\newtheorem{lemma}{Lemma}
\newtheorem{corollary}{Corollary}
\newcommand{\PC}{\operatorname{PC}}
	\title{Local Times of Optional Semimartingales}
	
	\author{Siham Bouhadou%
		\thanks{Cadi Ayyad University, Department of Mathematics,
			Faculty of Sciences Semlalia, B.P. 2390, Marrakesh, Morocco.
			E-mail: s.bouhadou@uca.ac.ma}}
	
	\date{\today}
	
\begin{document}
		
		\maketitle
		
		\begin{abstract}
			Inspired by a series of papers by Ouknine on local times of
			semimartingales, we establish several identities and inequalities
			for the local times of optional l\`adl\`ag semimartingales in a
			filtration which is not necessarily right-continuous. Our approach
			relies on a characterisation of local time in terms of the continuous
			part of a nondecreasing process. We derive a formula for the local
			time of the sum of two nonnegative optional semimartingales, from
			which several results follow by elementary arguments. We also study
			the behaviour of local times under certain transformations. In
			particular, we obtain a formula for the local time at zero of
			$\varphi(X)$ for a class of Borel functions $\varphi$ which need
			not be differences of two convex functions, provided that
			$\varphi(X)$ is an optional semimartingale.
		\end{abstract}
		
		

\section*{Introduction}
Local times have been extensively studied in the theory of semimartingales,
both for their intrinsic interest and for their numerous applications in
stochastic analysis. These include excursion theory and the study of
reflected processes. Local time techniques have also proved useful in
establishing pathwise uniqueness and comparison results for one-dimensional
stochastic differential equations. See, for instance,
Perkins~\cite{Perkins1982}, Le Gall~\cite{LeGall1983,LeGall1984},
Weinryb~\cite{Weinryb1983}, Ouknine~\cite{Ouknine1993} and
Benabdallah et al.~\cite{BBO2013,BBO2016}.

In $1980$, Yan~\cite{Yan1980} gave a useful characterisation of the local time of a
càdlàg semimartingale. In $1990$, Ouknine~\cite{Ouk} used this result to give
an elegant proof of the product formula for local times. In the same
paper, he also obtained a formula for the local time of the maximum of
two continuous semimartingales.

As regards inequalities, Coquet and Ouknine~\cite{CO}
established a comparison theorem for local times of càdlàg
semimartingales. Benabdallah, Bouhadou and Ouknine~\cite{BBO2013}
subsequently addressed this question at the level of the associated
measures, both in the continuous and càdlàg cases.

A common feature of the above results is the right continuity of the
underlying processes. It is natural to ask whether similar results hold
in the absence of this assumption. This leads us to consider optional
semimartingales in the sense of Galtchouk~\cite{G81,G85}.
Such processes admit both left and right limits and may exhibit jumps
from either side. The underlying filtration is not required to be
right-continuous.

Our aim is to extend some of the above identities and inequalities to the
setting of optional semimartingales. Following an idea of Yan~\cite{Yan1980},
we express the right local time at zero as twice the continuous part of
a suitable nondecreasing process. The presence of right jumps requires
some care in the identification of the continuous part. Rather than
passing to right-continuous processes, we work directly with the optional
calculus and the measures associated with the local times.

One of the main results of this paper concerns the local time of the sum
of two nonnegative optional làdlàg semimartingales. More precisely, if $X$ and
$Y$ are two such semimartingales, we show that
\[
dL_t^0(X+Y)
=\mathbf{1}_{\{X_{t-}=0\}}\,dL_t^0(Y)
+\mathbf{1}_{\{Y_{t-}=0\}}\,dL_t^0(X).
\]
As we shall see, this simple identity has several consequences.
Together with the support property of local times, it allows us to
derive, by elementary arguments, a comparison theorem and explicit
formulae for the local times of the maximum and minimum of two optional
semimartingales.

We further extend the product formula for local times to the optional
setting. Its proof relies on the above characterisation of local time
and the integration by parts formula for optional semimartingales.

We then turn to the study of local times of functions of optional
semimartingales. In the continuous case, this question was investigated
by Ouknine and Rutkowski \cite{OuknineRutkowski}, Émery and Yor
\cite{EmeryYor1998}, and Coquet and Ouknine
\cite{CO}.
A common feature of these works is the use of the generalised
Itô--Tanaka formula.

In contrast, our approach relies on the comparison theorem and
the addition formula established above, allowing us to dispense
with the regularity assumptions imposed on the function in
the aforementioned works.

More precisely, let $X$ be a nonnegative optional làdlàg
semimartingale and let $\varphi:[0,\infty)\to[0,\infty)$
be a Borel function vanishing only at zero.
If $\varphi(X)$ is an optional semimartingale and $\varphi$
admits a finite right derivative at zero, then
\[
L_t^0(\varphi(X))=\varphi'_+(0)L_t^0(X),
\qquad t\geq 0.
\]
In particular, $\varphi$ need not be a difference of two convex
functions.

An interesting consequence of this identity is that, under
suitable assumptions, the two sides of Jensen's inequality
have the same local time at zero.

We also give conditions under which the local time of a nonnegative
optional semimartingale vanishes. This leads to a sufficient condition
for the mutual singularity of two local time measures.

The organisation of the paper is as follows. We begin in Section~1 with
some preliminary results on local times. Section~2 contains the main
identities and inequalities. In Section~3, we study the behaviour of
local times under certain transformations.

\section{Local times of optional semimartingales}
\subsection{Stochastic integration with respect to
	optional semimartingales}

We work on a complete filtered probability space
$(\Omega,\mathcal F,(\mathcal F_t)_{t\ge0},\mathbb P)$.
The filtration need not be right-continuous.
We use the optional calculus of Galtchouk \cite{G81,G85}.
An optional semimartingale is an optional process which can be written
as $X=X_0+M+A$, where $M$ is an optional local martingale in the sense
of Galtchouk and $A$ is an adapted process of locally finite variation,
both starting from zero (see also \cite{KS}).
Such processes have left and right limits.
Relations between processes and random sets hold outside an evanescent set.
All identities between processes are understood up to indistinguishability;
identities and inequalities between local time measures hold pathwise
almost surely. Throughout, we use a decomposition
\[
X=X_0+X^r+X^g,\qquad X^r=M^r+A^r,\quad X^g=M^g+A^g.
\]
All four components start at zero. The c\`adl\`ag optional local martingale
$M^r$ contains the continuous local martingale part $X^c$.
The left-continuous optional local martingale $M^g$ is orthogonal to
c\`adl\`ag local martingales and is purely discontinuous.
The adapted finite variation processes $A^r$ and $A^g$ are right-
and left-continuous, respectively. We take the pathwise decomposition
of $A$, so that $A_t^g=\sum_{0\leq s<t}\Delta^+ A_s$ and
$A^r=A-A^g$.
Write $\Delta X_s=X_s-X_{s-}$ for $s>0$ and
$\Delta^+X_s=X_{s+}-X_s$ for $s\ge0$.
For a locally bounded predictable process $H$ and a locally bounded
optional process $K$, we write
\begin{equation}\label{eq:pair}
((H,K)\circ X)_t :=
\int_{(0,t]} H_s\,dX_s^r+\int_{[0,t)}K_s\,dX_{s+}^g.
\end{equation}
The second integral is taken in the sense of Galtchouk.
For iterated integrals we use the decomposition induced by \eqref{eq:pair}.
In general, the integral depends on the chosen decomposition. However,
if $H$ and $K$ coincide outside a thin set, the integral is independent of this choice by
\cite{KS}. 
\begin{lemma}\label{lem:assoc}
Let $X=X_0+X^r+X^g$ be an optional semimartingale
with a fixed decomposition, where $X^r$ is
right-continuous and $X^g$ is left-continuous.

Let $(H,U)$ be locally bounded predictable processes
and $(K,V)$ be locally bounded optional processes.
Then, for every $t\geq 0$,
\[
\bigl((H,K)\circ((U,V)\circ X)\bigr)_t
=\bigl((HU,KV)\circ X\bigr)_t.
\]
\end{lemma}

\begin{proof}
Set $Z=(U,V)\circ X$, with the induced decomposition. By definition,
\[
Z_t
=
\int_{(0,t]}U_s\,dX_s^r
+
\int_{[0,t)}V_s\,dX_{s+}^g.
\]

On the other hand,
\[
\begin{aligned}
	((H,K)\circ Z)_t
	&=
	\int_{(0,t]}H_s\,dZ_s^r
	+
	\int_{[0,t)}K_s\,dZ_{s+}^g\\
	&=
	\int_{(0,t]}H_sU_s\,dX_s^r
	+
	\int_{[0,t)}K_sV_s\,dX_{s+}^g\\
	&=((HU,KV)\circ X)_t,
\end{aligned}
\]
where the second equality follows from the
associativity of the usual stochastic integral
and the Galtchouk stochastic integral.
This completes the proof.
\end{proof}

\subsection{Tanaka's formula and local time}

Our starting point is Tanaka's formula in the optional setting
(see Lenglart~\cite{Lenglart}). We use the
Galtchouk--Lenglart change-of-variables formula
\cite{G81}, with the convention for right local time given below.
The positive part and the absolute value of an optional semimartingale
are again optional semimartingales.

\begin{proposition}[Tanaka's formula]\label{prop:tanaka}
Let $X=X_0+X^r+X^g$ be a l\`adl\`ag optional
semimartingale and set
\[
\operatorname{sgn}(x)
=\mathbf{1}_{\{x>0\}}-\mathbf{1}_{\{x\leq0\}}.
\]
Then there exists a unique (up to indistinguishability) continuous
nondecreasing adapted process $L^0(X)$, starting from zero, such that,
almost surely, for all $t\geq0$,
\begin{align}
	|X_t|={}&|X_0|
	+\int_{(0,t]}\operatorname{sgn}(X_{s-})\,dX_s^r
	+\int_{[0,t)}\operatorname{sgn}(X_s)\,dX_{s+}^g
	+L_t^0(X) \notag\\
	&+\sum_{0<s\leq t}
	\left(\Delta|X|_s
	-\operatorname{sgn}(X_{s-})\Delta X_s\right)
	\notag\\
	&+\sum_{0\leq s<t}
	\left(\Delta^+|X|_s
	-\operatorname{sgn}(X_s)\Delta^+X_s\right).
	\label{eq:tanaka}
\end{align}
\end{proposition}

The process $L^0(X)$ is called the right local time
of $X$ at zero. More generally, for any $a\in\mathbb{R}$,
we set
\[
L_t^a(X):=L_t^0(X-a),\qquad t\geq0.
\]
\begin{proposition}[Tanaka's formula for the positive part]
\label{prop:positive}
	Let $X=X_0+X^r+X^g$ be an optional
	làdlàg semimartingale.
	Then, for every $t\geq0$,
	\begin{align}
		X_t^+
		={}&X_0^+
		+\int_{(0,t]}
		\mathbf{1}_{\{X_{s-}>0\}}\,dX_s^r+\int_{[0,t)}
		\mathbf{1}_{\{X_s>0\}}\,dX_{s+}^g
		+\frac12 L_t^0(X)
		\nonumber\\
		&+\sum_{0<s\leq t}
		\left(
		\Delta(X^+)_s
		-\mathbf{1}_{\{X_{s-}>0\}}\Delta X_s
		\right)
		\nonumber\\
		&+\sum_{0\leq s<t}
		\left(
		\Delta^+(X^+)_s
		-\mathbf{1}_{\{X_s>0\}}\Delta^+X_s
		\right).
		\label{eq:tanaka-positive}
	\end{align}
\end{proposition}
\begin{proof}
	This result follows immediately by combining the identity  $2x^+=|x|+x$  with \eqref{eq:tanaka}.
	\end{proof}
In general, $L_t^0(X)$ and $L_t^0(-X)$ need not coincide.
We define the symmetric local time of $X$ at zero by
\[
\widehat{L}_t^0(X)
:=\frac{1}{2}\left(L_t^0(X)+L_t^0(-X)\right).
\]
Applying \eqref{eq:tanaka} to $X$ and $-X$, we obtain
\[
\begin{aligned}
	\widehat L_t^0(X)
	={}&|X_t|-|X_0|
	-\int_{(0,t]}\operatorname{sgn}_0(X_{s-})\,dX_s^r
	-\int_{[0,t)}\operatorname{sgn}_0(X_s)\,dX_{s+}^g\\
	&-\sum_{0<s\le t}
	\left(\Delta|X|_s
	-\operatorname{sgn}_0(X_{s-})\Delta X_s\right)
	-\sum_{0\le s<t}
	\left(\Delta^+|X|_s
	-\operatorname{sgn}_0(X_s)\Delta^+X_s\right),
\end{aligned}
\]
where
\[
\operatorname{sgn}_0(x)
=\mathbf1_{\{x>0\}}-\mathbf1_{\{x<0\}}.
\]
\subsection{Support and characterisation}
\begin{theorem}
\label{thm:support}
	Let $X=X_0+X^r+X^g$ be a real-valued optional
	l\`adl\`ag semimartingale. Then the measure
	$dL_s^0(X)$ is carried by the set
	\[
	\{s>0:X_{s-}=X_s=X_{s+}=0\}.
	\]
\end{theorem}
\begin{proof}
	Applying the Galtchouk--Lenglart formula to $X^2$
	and $|X|^2$, respectively, we obtain
	\begin{align}
		X_t^2={}&X_0^2
		+2\int_{(0,t]}X_{s-}\,dX_s^r
		+2\int_{[0,t)}X_s\,dX_{s+}^g\notag\\
		&+\langle X^c\rangle_t
		+\sum_{0<s\leq t}(\Delta X_s)^2
		+\sum_{0\leq s<t}(\Delta^+X_s)^2,
\label{eq:square-X}
	\end{align}
	and
	\begin{align*}
		|X_t|^2={}&|X_0|^2
		+2\int_{(0,t]}|X_{s-}|\,d(|X|)_s^r
		+2\int_{[0,t)}|X_s|\,d(|X|)_{s+}^g\\
		&+\langle (|X|)^c\rangle_t
		+\sum_{0<s\leq t}(\Delta|X|_s)^2
		+\sum_{0\leq s<t}(\Delta^+|X|_s)^2.
	\end{align*}
By Tanaka's formula,
\[
(|X|)^c_t=\int_0^t\operatorname{sgn}(X_{s-})\,dX_s^c.
\]
\[
\langle (|X|)^c\rangle_t
=\int_0^t\operatorname{sgn}^2(X_{s-})\,d\langle X^c\rangle_s
=\langle X^c\rangle_t.
\]
Using again Tanaka's formula, Lemma~\ref{lem:assoc}, the independence of
the decomposition for the pairs involved, and the identity
$|x|\operatorname{sgn}(x)=x$, we get
\begin{align*}
	|X_t|^2={}&|X_0|^2
	+2\int_{(0,t]}X_{s-}\,dX_s^r
	+2\int_{[0,t)}X_s\,dX_{s+}^g\\
	&+2\int_0^t|X_{s-}|\,dL_s^0(X)
	+\langle X^c\rangle_t\\
	&+\sum_{0<s\leq t}
	\Big[
	2|X_{s-}|\big(
	\Delta|X|_s
	-\operatorname{sgn}(X_{s-})\Delta X_s
	\big)
	+(\Delta|X|_s)^2
	\Big]\\
	&+\sum_{0\leq s<t}
	\Big[
	2|X_s|\big(
	\Delta^+|X|_s
	-\operatorname{sgn}(X_s)\Delta^+X_s
	\big)
	+(\Delta^+|X|_s)^2
	\Big].
\end{align*}
Now, observe that for any $x,y\in\mathbb{R}$,
\begin{align*}
	&2|x|\big(|y|-|x|
	-\operatorname{sgn}(x)(y-x)\big)
	+(|y|-|x|)^2\\
	&\qquad=y^2-x^2-2x(y-x)\\
	&\qquad=(y-x)^2.
\end{align*}
Thus,
\begin{align*}
	|X_t|^2={}&|X_0|^2
	+2\int_{(0,t]}X_{s-}\,dX_s^r
	+2\int_{[0,t)}X_s\,dX_{s+}^g\\
	&+2\int_0^t|X_{s-}|\,dL_s^0(X)
	+\langle X^c\rangle_t\\
	&+\sum_{0<s\leq t}(\Delta X_s)^2
	+\sum_{0\leq s<t}(\Delta^+X_s)^2.
\end{align*}
Comparing the latter equality with
\eqref{eq:square-X}, we obtain
\[
\int_0^t|X_{s-}|\,dL_s^0(X)=0.
\]
Since $L^0(X)$ is increasing, the measure
$dL_s^0(X)$ is carried by $\{X_{s-}=0\}$.
Finally, since the paths of $X$ have at most
countably many discontinuities and $L^0(X)$
is continuous, we get the desired result.
\end{proof}

\begin{lemma}
\label{lem:local}
	Let $X=X_0+X^r+X^g$ be a real-valued
	optional làdlàg semimartingale.
	Then, for every $t\geq0$, almost surely,
	\begin{align}
		L_t^0(X)&=2\Bigg[
		\int_{(0,t]}
		\mathbf1_{\{X_{s-}=0\}}\,d(X^+)^r_s
		-\sum_{0<s\le t}
		\mathbf1_{\{X_{s-}=0\}}X_s^+
\notag\\ &\qquad +\int_{[0,t)}
		\mathbf1_{\{X_s=0\}}\,d(X^+)^g_{s+}
		-\sum_{0\le s<t}
		\mathbf1_{\{X_s=0\}}(X_{s+})^+
		\Bigg].
		\label{eq:local1}
	\end{align}
	Moreover,
	\begin{align}
		L_t^0(X)&=2\Bigg[
		\int_{(0,t]}
		\mathbf1_{\{X_{s-}\le0\}}\,d(X^+)^r_s
		-\sum_{0<s\le t}
		\mathbf1_{\{X_{s-}\le0\}}X_s^+
\notag\\ &\qquad +\int_{[0,t)}
		\mathbf1_{\{X_s\le0\}}\,d(X^+)^g_{s+}
		-\sum_{0\le s<t}
		\mathbf1_{\{X_s\le0\}}(X_{s+})^+
		\Bigg].
		\label{eq:local2}
	\end{align}
\end{lemma}
\begin{proof}
	By applying the pair of zero-set indicators to \eqref{eq:tanaka-positive}, using Lemma~\ref{lem:assoc}, we obtain
	\begin{align*}
		&\int_{(0,t]}\mathbf{1}_{\{X_{s-}=0\}}\,d(X^+)_s^r
		+\int_{[0,t)}\mathbf{1}_{\{X_s=0\}}\,d(X^+)_{s+}^g\\
		&\quad=\frac12\int_0^t
		\mathbf{1}_{\{X_{s-}=0\}}\,dL_s^0(X)\\
		&\qquad+\sum_{0<s\leq t}
		\mathbf{1}_{\{X_{s-}=0\}}X_s^+
		+\sum_{0\leq s<t}
		\mathbf{1}_{\{X_s=0\}}(X_{s+})^+.
	\end{align*}
	Since $dL_s^0(X)$ is carried by $\{X_{s-}=0\}$,
	we obtain~\eqref{eq:local1}.
	The proof of~\eqref{eq:local2} is similar.
\end{proof}
\begin{corollary}
\label{cor:positive}
	Let $X$ be an optional làdlàg semimartingale. Then,
	for every $t\geq 0$, almost surely,
	\[
	L_t^0(X^+)=L_t^0(X).
	\]
\end{corollary}
\begin{proof}
	Applying \eqref{eq:local1} to $X^+$ and observing that
	$\{(X^+)_{s-}=0\}=\{X_{s-}\leq 0\}$ and
	$\{X_s^+=0\}=\{X_s\leq 0\}$,
	we obtain the result by \eqref{eq:local2}.
\end{proof}
For a finite variation process $D$, let $\PC(D)$ denote its continuous
part starting from zero.
\\
The following lemma extends to optional semimartingales the
characterisation of local time due to Yan~\cite{Yan1980}; see also
Émery and Yor~\cite{EmeryYor1998} in the continuous case.
\begin{lemma}
\label{lem:pc}
	Let $X$ be a real-valued optional làdlàg
	semimartingale. Define the process $V(X)$ by
\[
\begin{aligned}
V_t(X)&=\bigg(\left(\mathbf{1}_{\{(X^+)_-=0\}},
\mathbf{1}_{\{X^+=0\}}\right)\circ X^+\bigg)_t\\
&=\int_{(0,t]}\mathbf{1}_{\{(X^+)_{s-}=0\}}\,d(X^+)^r_s
+\int_{[0,t)}\mathbf{1}_{\{X_s^+=0\}}\,d(X^+)^g_{s+}.
\end{aligned}
\]
	Then $V(X)$ is a nondecreasing process of
	finite variation, and its continuous part
	is given by
	\[
	\PC(V(X))_t=\frac12 L_t^0(X),
	\qquad t\geq 0.
	\]
\end{lemma}
\begin{proof}
	By definition,
	\[
	\begin{aligned}
		V_t(X)
		=\int_{(0,t]}
		\mathbf{1}_{\{(X^+)_{s-}=0\}}
		\,d(X^+)^r_s
		\quad+\int_{[0,t)}
		\mathbf{1}_{\{X_s^+=0\}}
		\,d(X^+)^g_{s+}.
	\end{aligned}
	\]
Since $\{(X^+)_{s-}=0\}=\{X_{s-}\leq 0\}$ and
$\{X_s^+=0\}=\{X_s\leq 0\}$, it follows from \eqref{eq:local2} that
\[
\begin{aligned}
	V_t(X)
	&=\frac12 L_t^0(X)
	+\sum_{0<s\leq t}
	\mathbf{1}_{\{(X^+)_{s-}=0\}}X_s^+
	\quad+\sum_{0\leq s<t}
	\mathbf{1}_{\{X_s^+=0\}}(X_{s+})^+.
\end{aligned}
\]
Thus $V(X)$ is nondecreasing. Thus
\[
\PC(V(X))_t=\frac12 L_t^0(X).
\]
\end{proof}
\begin{remark}\label{rem:pc-weight}
	For the finite variation process $V(X)$, we may use its pathwise
	decomposition, which by the preceding proof is given by
	\begin{align*}
		V_t^r(X)
		&=\frac12 L_t^0(X)
		+\sum_{0<s\leq t}
		\mathbf{1}_{\{X_{s-}\leq 0\}}X_s^+,\\
		V_t^g(X)
		&=\sum_{0\leq s<t}
		\mathbf{1}_{\{X_s\leq 0\}}(X_{s+})^+.
	\end{align*}
	Let $H$ and $K$ be locally bounded predictable and optional
	processes, respectively, coinciding outside a thin set.
	By \cite{KS}, the integral
	$(H,K)\circ V(X)$ is independent of the decomposition of $V(X)$.
	Using the above pathwise decomposition, we obtain
	\begin{equation}\label{eq:pc-weight}
		\PC\big((H,K)\circ V(X)\big)_t
		=\frac12\int_0^t H_s\,dL_s^0(X).
	\end{equation}
\end{remark}
\begin{remark}
\label{rem:hom}
	Since $V(\lambda X)=\lambda V(X)$ for every
	$\lambda>0$, it follows from Lemma~\ref{lem:pc} that
	\[
	L_t^0(\lambda X)=\lambda L_t^0(X).
	\]
\end{remark}
\section{Identities and inequalities for local times}
\subsection{Additivity and comparison of local times}
\begin{theorem}
\label{thm:sum}
	Let $X$ and $Y$ be two optional làdlàg semimartingales.
	Then, for every $t\geq 0$, almost surely,
	\[
	L_t^0(X^++Y^+)
	=\int_0^t \mathbf{1}_{\{(Y^+)_{s-}=0\}}\,dL_s^0(X)
	+\int_0^t \mathbf{1}_{\{(X^+)_{s-}=0\}}\,dL_s^0(Y).
	\]
\end{theorem}
\begin{proof}
	By the independence of the integral from the decomposition for
	these pairs, we may use the decomposition of $X^++Y^+$ induced
	by those of $X^+$ and $Y^+$. By Lemma~\ref{lem:pc}, we have
	\[
	\begin{aligned}
		L_t^0(X^++Y^+)
		&=2\PC\left(
		\int_{(0,\cdot]}
		\mathbf{1}_{\{(X^+)_{s-}+(Y^+)_{s-}=0\}}
		\,d(X^++Y^+)^r_s
		\right.\\
		&\qquad\qquad\left.
		+\int_{[0,\cdot)}
		\mathbf{1}_{\{X_s^++Y_s^+=0\}}
		\,d(X^++Y^+)^g_{s+}
		\right)_t.
	\end{aligned}
	\]
	Since $X^+$ and $Y^+$ are nonnegative, we have
	\[
	\mathbf{1}_{\{(X^+)_{s-}+(Y^+)_{s-}=0\}}
	=\mathbf{1}_{\{(X^+)_{s-}=0\}}
	\mathbf{1}_{\{(Y^+)_{s-}=0\}}
	\]
	and
	\[
	\mathbf{1}_{\{X_s^++Y_s^+=0\}}
	=\mathbf{1}_{\{X_s^+=0\}}
	\mathbf{1}_{\{Y_s^+=0\}}.
	\]
Thus, by Lemma~\ref{lem:assoc},
\[
\begin{aligned}
L_t^0(X^++Y^+)
&=2\PC\bigg(\left(\mathbf{1}_{\{(Y^+)_-=0\}},
\mathbf{1}_{\{Y^+=0\}}\right)\circ V(X)\bigg)_t\\
&\quad+2\PC\bigg(\left(\mathbf{1}_{\{(X^+)_-=0\}},
\mathbf{1}_{\{X^+=0\}}\right)\circ V(Y)\bigg)_t.
\end{aligned}
\]
The two components of each pair coincide outside thin sets, so that the
pathwise decompositions of $V(X)$ and $V(Y)$ may be used.
Applying \eqref{eq:pc-weight} to each term gives
	\[
	\begin{aligned}
		L_t^0(X^++Y^+)
		&=\int_0^t\mathbf{1}_{\{(Y^+)_{s-}=0\}}\,dL_s^0(X)
		+\int_0^t\mathbf{1}_{\{(X^+)_{s-}=0\}}\,dL_s^0(Y)
	\end{aligned}
	\]
\end{proof}
	\begin{remark}
\label{rem:sum}
		Since $dL_s^0(X)$ and $dL_s^0(Y)$ are carried by
		$\{X_{s-}=0\}$ and $\{Y_{s-}=0\}$, respectively,
		the preceding formula can also be written as
		\[
		L_t^0(X^++Y^+)
		=\int_0^t
		\mathbf{1}_{\{(X^+)_{s-}=(Y^+)_{s-}=0\}}
		\bigl(dL_s^0(X)+dL_s^0(Y)\bigr).
		\]
	\end{remark}
	\begin{remark}\label{sum}
		As an immediate consequence of Theorem~\ref{thm:sum}, for any two
		nonnegative optional semimartingales $A$ and $B$ and any
		predictable set $H\subseteq\{A_-=B_-=0\}$, we have
		\begin{align*}
			\mathbf{1}_H\,dL^0(A+B)
			&=\mathbf{1}_H\mathbf{1}_{\{B_-=0\}}\,dL^0(A)
			+\mathbf{1}_H\mathbf{1}_{\{A_-=0\}}\,dL^0(B)\\
			&=\mathbf{1}_H\,dL^0(A)+\mathbf{1}_H\,dL^0(B).
		\end{align*}
		This observation will be useful in the sequel.
	\end{remark}
\begin{corollary}
\label{cor:abs}
	Let $X$ be an optional làdlàg semimartingale. Then,
	for every $t\geq 0$, almost surely,
	\[
	L_t^0(|X|)=L_t^0(X)+L_t^0(-X)=2\widehat{L}_t^0(X).
	\]
\end{corollary}
\begin{proof}
	Applying Remark~\ref{rem:sum} to $X$ and $-X$, we obtain
	\[
	\begin{aligned}
		L_t^0(|X|)
		&=L_t^0(X^++X^-)\\
		&=\int_0^t\mathbf{1}_{\{X_{s-}=0\}}
		\bigl(dL_s^0(X)+dL_s^0(-X)\bigr)\\
		&=L_t^0(X)+L_t^0(-X).
	\end{aligned}
	\]
	The last equality follows from the support property
	of local time.
\end{proof}
	\begin{corollary}
\label{cor:add}
		Let $X$ and $Y$ be two nonnegative optional làdlàg
		semimartingales such that
		\[
		\{X_-=0\}\subseteq\{Y_-=0\}.
		\]
		Then,
		\[
		dL_t^0(X)\leq dL_t^0(X+Y).
		\]
		Moreover, if $\{X_-=0\}=\{Y_-=0\}$, then
		\[
		L_t^0(X+Y)=L_t^0(X)+L_t^0(Y).
		\]
	\end{corollary}
	\begin{proof}
		By Theorem~\ref{thm:sum}, we have
		\[
		L_t^0(X+Y)
		=\int_0^t\mathbf{1}_{\{Y_{s-}=0\}}\,dL_s^0(X)
		+\int_0^t\mathbf{1}_{\{X_{s-}=0\}}\,dL_s^0(Y).
		\]
		Since $dL_s^0(X)$ is carried by $\{X_-=0\}$
		and $\{X_-=0\}\subseteq\{Y_-=0\}$, we obtain
		\[
		L_t^0(X+Y)
		=L_t^0(X)+\int_0^t
		\mathbf{1}_{\{X_{s-}=0\}}\,dL_s^0(Y).
		\]
		Hence the first assertion. The second one follows
		by the same argument applied to $Y$.
	\end{proof}
\begin{corollary}[A Jensen-type inequality for local times]
\label{cor:jensen}
	Let $X$ and $Y$ be two nonnegative optional semimartingales.
	Then, for any $\lambda\in[0,1]$, we have
	\[
	dL_t^0\bigl(\lambda X+(1-\lambda)Y\bigr)
	\leq \lambda\,dL_t^0(X)+(1-\lambda)\,dL_t^0(Y).
	\]
\end{corollary}
\begin{proof}
	We may assume that $\lambda\in(0,1)$.
	By the formula for the local time of the sum and the
	homogeneity of local time, we have
	\begin{align*}
		dL_t^0\bigl(\lambda X+(1-\lambda)Y\bigr)
		&=\lambda\mathbf{1}_{\{Y_{t-}=0\}}\,dL_t^0(X) +(1-\lambda)\mathbf{1}_{\{X_{t-}=0\}}\,dL_t^0(Y)\\
		&\leq \lambda\,dL_t^0(X)+(1-\lambda)\,dL_t^0(Y).
	\end{align*}
\end{proof}
For comparison in the càdlàg case, see Coquet and Ouknine
\cite{CO}. We use the sum formula to compare the
local time measures directly.

\begin{theorem}
\label{thm:compare}
	Let $X$ and $Y$ be two real-valued optional
	làdlàg semimartingales such that
	\[
	X^+\leq Y^+
	\]
	and
	\[
	\{X=0\}\subseteq\{Y=0\}.
	\]
	Then
	\[
	dL^0(X)\leq dL^0(Y).
	\]
	In particular,
	\[
	dL^0(X)\ll dL^0(Y).
	\]
\end{theorem}
\begin{proof}
	Since $X^+\leq Y^+$, both $X^+$ and
	$Y^+-X^+$ are nonnegative. Hence, applying
	the local time formula for the sum to
	\[
	Y^+=X^++(Y^+-X^+),
	\]
	we obtain
	\[
	\begin{aligned}
		L_t^0(Y^+)
		&=\int_{(0,t]}
		\mathbf{1}_{\{(Y^+)_{s-}=(X^+)_{s-}\}}
		\,dL_s^0(X^+)\\
		&\quad+\int_{(0,t]}
		\mathbf{1}_{\{(X^+)_{s-}=0\}}
		\,dL_s^0(Y^+-X^+).
	\end{aligned}
	\]
By Corollary~\ref{cor:positive}, $L^0(X^+)=L^0(X)$ and
$L^0(Y^+)=L^0(Y)$. Since $dL^0(X)$ is carried by $\{X=0\}$,
the inclusion of zero sets implies $X_-=Y_-=0$ for $dL^0(X)$-almost
every time, because the discontinuities of $X$ and $Y$ are countable
and $dL^0(X)$ is diffuse. The first integral therefore equals
$L_t^0(X)$.
	Thus,
	\[
	dL^0(Y)-dL^0(X)
	=
	\mathbf{1}_{\{X_-\leq0\}}
	\,dL^0(Y^+-X^+)\geq0,
	\]
	which yields the desired result.
\end{proof}
\begin{remark}\label{rem:zeros}
The same conclusion holds if the inclusion is imposed on the
left zero sets or on the sets $\{X_-=X=X_+=0\}$ and
$\{Y_-=Y=Y_+=0\}$. Indeed, these zero sets differ from the
current zero sets only at countably many times on each path.
The same observation allows current values in place of left
limits in the integrands of Theorem~\ref{thm:sum}.
\end{remark}
The following corollary is closely related to the
results of Émery and Yor \cite{EmeryYor1998}
in the continuous case and of Coquet and Ouknine
\cite[Corollary~1]{CO} in the càdlàg case.
\begin{corollary}
\label{cor:norm}
Let $X^1,\ldots,X^n$ be nonnegative optional
semimartingales. Assume that
\[
R=\left(\sum_{i=1}^n(X^i)^2\right)^{1/2}
\]
is an optional semimartingale. Set
\[
H=\bigcap_{i=1}^n\{X^i=0\}.
\]
Then
\[
L^0(R)\equiv0
\quad\Longleftrightarrow\quad
\mathbf{1}_H\,dL^0(X^i)=0,
\qquad i=1,\ldots,n.
\]
\end{corollary}
\begin{proof}
Set $S=\sum_{i=1}^n X^i$. Since
\[
R\leq S\leq\sqrt{n}\,R
\]
and $R$ and $S$ have the same zeros, the comparison
theorem yields
\[
L_t^0(R)\leq L_t^0(S)
\leq\sqrt{n}\,L_t^0(R).
\]
On the other hand, repeated application of the
formula for the local time of the sum and Remark~\ref{rem:zeros} give
\[
dL_t^0(S)
=\sum_{i=1}^n\mathbf{1}_H(t)\,dL_t^0(X^i).
\]
The conclusion follows from the nonnegativity
of the measures involved.
\end{proof}
\subsection{Local time of the product}
For two optional semimartingales $U$ and $W$, we use the covariation
\[
[U,W]_t=\langle U^c,W^c\rangle_t
+\sum_{0<s\leq t}\Delta U_s\Delta W_s
+\sum_{0\leq s<t}\Delta^+U_s\Delta^+W_s.
\]
It is of locally finite variation and its continuous part is
$\PC([U,W])=\langle U^c,W^c\rangle$.
The integration by parts formula follows from the Galtchouk--Lenglart
formula by polarisation:
\[
U_tW_t=U_0W_0+((U_-,U)\circ W)_t
+((W_-,W)\circ U)_t+[U,W]_t.
\]
The following result extends to optional semimartingales the product formula for local times originally established by Yan \cite{Yan1980} and subsequently presented in an elegant way by Ouknine \cite{Ouk}.
\begin{theorem}
\label{thm:product}
	Let $X$ and $Y$ be two real-valued optional
	làdlàg semimartingales. Then, for every $t\geq 0$,
	\[
	L_t^0((XY)^+)
	=
	L_t^0(X^+Y^+)+L_t^0(X^-Y^-).
	\]
	Moreover,
	\[
	\begin{aligned}
		L_t^0(XY)
		&=\int_{(0,t]}(Y^+)_{s-}\,dL_s^0(X)
		+\int_{(0,t]}(X^+)_{s-}\,dL_s^0(Y)
\\ &\quad +\int_{(0,t]}Y_{s-}^-\,dL_s^0(-X)
		+\int_{(0,t]}X_{s-}^-\,dL_s^0(-Y).
	\end{aligned}
	\]
\end{theorem}
\begin{proof}
	We have
	\[
	(XY)^+=X^+Y^++X^-Y^-.
	\]
Set $Z=X^+Y^+-X^-Y^-$. Since
$(X^+Y^+)(X^-Y^-)=0$, we have
\[
Z^+=X^+Y^+,\quad Z^-=X^-Y^-
\quad\text{and}\quad |Z|=(XY)^+.
\]
Thus, by Corollaries~\ref{cor:abs} and~\ref{cor:positive},
\[
\begin{aligned}
	L_t^0((XY)^+)
	&=L_t^0(|Z|)\\
	&=L_t^0(Z)+L_t^0(-Z)\\
	&=L_t^0(X^+Y^+)+L_t^0(X^-Y^-).
\end{aligned}
\]
To prove the second assertion, set $U=X^+$ and $W=Y^+$.
Observe that
\[
W\mathbf{1}_{\{UW=0\}}
=W\mathbf{1}_{\{U=0\}},
\qquad
U\mathbf{1}_{\{UW=0\}}
=U\mathbf{1}_{\{W=0\}}.
\]
Thus, by integration by parts and Lemma~\ref{lem:assoc}, using the independence
of the integral from the decomposition for the pairs involved, we have
\[
V(UW)=I_1+I_2+I_3,
\]
where
\[
\begin{aligned}
	I_1&=(W_-,W)\circ V(U),\\
	I_2&=(U_-,U)\circ V(W),\\
	I_3&=\left(
	\mathbf{1}_{\{U_-W_-=0\}},
	\mathbf{1}_{\{UW=0\}}
	\right)\circ[U,W].
\end{aligned}
\]
By \eqref{eq:pc-weight}, we have
\[
\PC(I_1)_t
=\frac12\int_{(0,t]}W_{s-}\,dL_s^0(U)
\]
and
\[
\PC(I_2)_t
=\frac12\int_{(0,t]}U_{s-}\,dL_s^0(W).
\]
For $I_3$, the jump terms contribute no continuous part.
By \eqref{eq:tanaka-positive} the continuous martingale parts of
$U,W$ have integrands $\mathbf1_{\{X_->0\}},\mathbf1_{\{Y_->0\}}$
against $X^c,Y^c$, respectively. Hence
\[
\begin{aligned}
	d\PC(I_3)_s
	&=\mathbf{1}_{\{U_{s-}W_{s-}=0\}}
	\,d\langle U^c,W^c\rangle_s\\
	&=\mathbf{1}_{\{(X^+)_{s-}(Y^+)_{s-}=0\}}
	\mathbf{1}_{\{X_{s-}>0\}}
	\mathbf{1}_{\{Y_{s-}>0\}}
	\,d\langle X^c,Y^c\rangle_s\\
	&=0.
\end{aligned}
\]
Consequently,
\[
\begin{aligned}
	L_t^0(X^+Y^+)
	&=2\PC(V(UW))_t\\
	&=\int_{(0,t]}(Y^+)_{s-}\,dL_s^0(X)
	+\int_{(0,t]}(X^+)_{s-}\,dL_s^0(Y).
\end{aligned}
\]
Replacing $X$ and $Y$ by $-X$ and $-Y$, respectively,
and using the first assertion, we obtain the desired
result.
\end{proof}
The symmetric version follows by applying Theorem~\ref{thm:product} to $|X|$ and $|Y|$.\\
As a consequence of the product formula, we obtain the following
analogue, in the setting of optional semimartingales, of a result
due to Az\'ema and Yor \cite{AzemaYor1992}.
\begin{corollary}
\label{cor:sym}
	Let $X$ and $Y$ be two optional semimartingales and
	let $\widehat L^0$ denote the symmetric local time
	at zero. Then
	\begin{align*}
		\mathbf{1}_{\{Y_t=0\}}\,d\widehat L_t^0(XY)
		&=|X_t|\,d\widehat L_t^0(Y),\\
		\mathbf{1}_{\{Y_t\neq0\}}\,d\widehat L_t^0(XY)
		&=|Y_t|\,d\widehat L_t^0(X).
	\end{align*}
	In particular,
	\[
	\mathbf{1}_{\{X_t=Y_t=0\}}\,
	d\widehat L_t^0(XY)=0.
	\]
\end{corollary}
\begin{proof}
By Corollary~\ref{cor:abs},
$\widehat L_t^0(XY)=\tfrac12 L_t^0(|X||Y|)$.
Theorem~\ref{thm:product} and Corollary~\ref{cor:abs} applied to
$X$ and $Y$ give, since the local time measures are diffuse,
	\[
	d\widehat L_t^0(XY)
	=|X_t|\,d\widehat L_t^0(Y)
	+|Y_t|\,d\widehat L_t^0(X).
	\]
	The result follows immediately from the fact that
	$d\widehat L_t^0(Y)$ is carried by $\{Y_t=0\}$.
\end{proof}
	\begin{remark}
		It follows that the two measures
		\[
		|X_t|\,d\widehat L_t^0(Y)
		\quad\text{and}\quad
		|Y_t|\,d\widehat L_t^0(X)
		\]
		are mutually singular.
	\end{remark}
\subsection{Local times of the maximum and minimum}

\begin{proposition}\label{prop-sum}
	Let $X$ and $Y$ be two optional semimartingales. Then,
	for all $t\geq0$,
	\[
	L_t^0(X\vee Y)+L_t^0(X\wedge Y)
	=L_t^0(X)+L_t^0(Y).
	\]
\end{proposition}

\begin{proof}
	By Corollary~1, we may assume, without loss of generality,
	that $X$ and $Y$ are nonnegative. Set $M=X\vee Y$ and
	$m=X\wedge Y$.
	
	Since $M+m=X+Y$, Remark~\ref{sum} yields, on
	$\{X_-=Y_-=0\}$,
	\[
	dL^0(M)+dL^0(m)=dL^0(X)+dL^0(Y).
	\]
	
	On $\{X_->0,Y_-=0\}$, writing
	\[
	Y=m+(Y-X)^+
	\]
	and applying Remark~\ref{sum} together with the support
	property, we obtain
	\[
	dL^0(Y)=dL^0(m)+dL^0(Y-X)=dL^0(m).
	\]
	Moreover, since $M_-=X_->0$, we have
	$dL^0(M)=dL^0(X)=0$ on this set.
	
	By symmetry, the same conclusion holds on
	$\{X_-=0,Y_->0\}$ after interchanging \\$X$ and $Y$.
	
	Finally, on $\{X_->0,Y_->0\}$, all four local time
	measures vanish by the support property.
	
	Summing the above identities completes the proof.
\end{proof}
\begin{theorem}
\label{thm:max}
	Let $X$ and $Y$ be two optional semimartingales.
	Then
	\[
	\begin{aligned}
		L_t^0(X\vee Y)
		&=\int_{(0,t]}
		\mathbf{1}_{\{Y_{s-}\leq 0\}}\,dL_s^0(X)
		\quad+\int_{(0,t]}
		\mathbf{1}_{\{X_{s-}<0\}}\,dL_s^0(Y)
\\ &\quad +\int_{(0,t]}
		\mathbf{1}_{\{X_{s-}=Y_{s-}=0\}}
		\,dL_s^0(Y^+-X^+).
	\end{aligned}
	\]
\end{theorem}
\begin{proof}
	Set
	\[
	A=\{X_-<0,Y_-=0\},\quad
	B=\{X_-=0,Y_-<0\},\quad
	C=\{X_-=Y_-=0\}.
	\]
	On $A$, since $(X\wedge Y)_-=X_-<0$, the support
	property and Proposition~\ref{prop-sum} yield
	\[
	\mathbf{1}_A\,dL^0(X\vee Y)
	=\mathbf{1}_{\{X_-<0\}}\,dL^0(Y).
	\]
	Similarly,
	\[
	\mathbf{1}_B\,dL^0(X\vee Y)
	=\mathbf{1}_{\{Y_-<0\}}\,dL^0(X).
	\]
	On $C$, writing
	\[
	(X\vee Y)^+=X^++(Y^+-X^+)^+
	\]
	and applying Remark~\ref{sum}, we obtain
	\[
	\mathbf{1}_C\,dL^0(X\vee Y)
	=\mathbf{1}_{\{Y_-=0\}}\,dL^0(X)
	+\mathbf{1}_C\,dL^0(Y^+-X^+).
	\]
	Since $dL^0(X\vee Y)$ is carried by the disjoint union
	$A\cup B\cup C$, the result follows by summing the above
	identities.
\end{proof}

\begin{corollary}
\label{cor:min}
	Let $X$ and $Y$ be two optional semimartingales.
	Then
	\[
	\begin{aligned}
		L_t^0(X\wedge Y)
		&=\int_{(0,t]}
		\mathbf{1}_{\{Y_{s-}>0\}}\,dL_s^0(X)
		+\int_{(0,t]}
		\mathbf{1}_{\{X_{s-}\geq0\}}\,dL_s^0(Y)
\\ &\quad -\int_{(0,t]}
		\mathbf{1}_{\{X_{s-}=Y_{s-}=0\}}
		\,dL_s^0(Y^+-X^+).
	\end{aligned}
	\]
\end{corollary}
\begin{proof}
	By Proposition~\ref{prop-sum}, we have
	\[
	L_t^0(X\wedge Y)
	=L_t^0(X)+L_t^0(Y)-L_t^0(X\vee Y).
	\]
	The result follows immediately from the preceding theorem.
\end{proof}
\begin{lemma}
\label{lem:truncate}
	Let $X$ be an optional semimartingale. Then, for every
	$\varepsilon>0$,
	\[
	L_t^0(X\wedge\varepsilon)=L_t^0(X), \qquad t\geq 0.
	\]
\end{lemma}
\begin{proof}
Apply Corollary~\ref{cor:min} with $Y\equiv\varepsilon$.
Since $Y_->0$ and $L^0(Y)=0$, only the first term remains,
and its indicator equals one.
\end{proof}
\section{Local times of functions of optional semimartingales}
Theorem~\ref{thm:product} gives $L^0(X^2)=0$ for every optional
semimartingale $X$. We first record a consequence of the sum formula.
\begin{lemma}
\label{lem:perturb}
	Let $X$ and $R$ be two nonnegative optional
	semimartingales such that
	\[
	\{X=0\}\subseteq\{R=0\}
	\quad\text{and}\quad L^0(R)\equiv0.
	\]
	Then
	\[
	L_t^0(X+R)=L_t^0(X),\qquad t\geq0.
	\]
\end{lemma}
\begin{proof}
	By the formula for the local time of the sum and Remark~\ref{rem:zeros},
	\begin{align*}
		L_t^0(X+R)
		&=\int_0^t\mathbf{1}_{\{R_s=0\}}\,dL_s^0(X)
		+\int_0^t\mathbf{1}_{\{X_s=0\}}\,dL_s^0(R)\\
		&=L_t^0(X),
	\end{align*}
	since $dL_s^0(X)$ is carried by $\{X_s=0\}$
	and $L^0(R)$ vanishes identically.
\end{proof}
In particular, for nonnegative $X$, taking $R=X^2$ and using the
product formula, we obtain
\[
L_t^0(X+X^2)=L_t^0(X).
\]

\subsection{Some applications}

\begin{theorem}
	\label{thm:stability}
	Let $U$ and $V$ be two nonnegative optional semimartingales
	such that
	\[
	\{U=0\}=\{V=0\}.
	\]
	Assume that there exists a constant $c\geq 0$ such that,
	for every $\varepsilon>0$, there exists a deterministic $\delta>0$ for which
	\[
	|U-cV|\leq \varepsilon V
	\quad\text{on }\{V\leq\delta\}.
	\]
	Then
	\[
	L_t^0(U)=cL_t^0(V), \qquad t\geq 0.
	\]
\end{theorem}
\begin{proof}
	Let $\varepsilon>0$ and choose $\delta>0$ as in the assumption.
	On $\{V\leq\delta\}$, we have
	\[
	|U-cV|\leq\varepsilon V,
	\]
	whereas on $\{V>\delta\}$,
	\[
	|U-cV|\leq U+cV
	\leq\frac{1+c}{\delta}(U+V)^2.
	\]
	Thus, setting $Z=\frac{1+c}{\delta}(U+V)^2$, we obtain
	\[
	|U-cV|\leq\varepsilon V+Z.
	\]
	In particular,
	\[
	U\leq(c+\varepsilon)V+Z
	\quad\text{and}\quad
	(c-\varepsilon)V\leq U+Z.
	\]
	Since $U$, $V$ and $Z$ have the same zeros and $L^0(Z)=0$,
	the comparison theorem, Lemma~5 and homogeneity yield
	\[
	\begin{aligned}
		L_t^0(U)
		&\leq L_t^0((c+\varepsilon)V+Z)
		=(c+\varepsilon)L_t^0(V),\\
		(c-\varepsilon)L_t^0(V)
		&\leq L_t^0(U+Z)
		=L_t^0(U),
	\end{aligned}
	\]
	where the second inequality is immediate if $c\leq\varepsilon$.
	Taking $\varepsilon=1/n$ and letting $n\to\infty$ completes
	the proof.
\end{proof}
\begin{corollary}
	\label{cor:transformation}
	Let $X$ be a nonnegative optional semimartingale and let
	$\varphi:[0,\infty)\to[0,\infty)$ be a Borel function
	such that $\varphi(0)=0$ and $\varphi(x)>0$ for all $x>0$.
	Assume that $\varphi(X)$ is an optional semimartingale
	and that $\varphi$ admits a finite right derivative at zero.
	Then
	\[
	L_t^0(\varphi(X))=\varphi'_+(0)L_t^0(X),
	\qquad t\geq 0.
	\]
\end{corollary}
\begin{proof}
	Since
	\[
	\lim_{x\downarrow 0}\frac{\varphi(x)}{x}
	=\varphi'_+(0),
	\]
	the result follows from Theorem~\ref{thm:stability}
	by taking $U=\varphi(X)$, $V=X$ and
	$c=\varphi'_+(0)$.
\end{proof}

\begin{remark}
	In particular, the preceding corollary applies to any
	nonnegative convex function $\varphi$ vanishing only at
	zero, provided that $\varphi(X)$ is an optional
	semimartingale.
\end{remark}

\begin{corollary}
\label{cor:power}
	Let $X$ be a nonnegative optional semimartingale and let $q>1$.
	Assume that $X^q$ is an optional semimartingale. Then
	\[
	L_t^0(X^q)=0,\qquad t\geq 0.
	\]
\end{corollary}
\begin{proof}
	Apply Corollary~\ref{cor:transformation} to $\varphi(x)=x^q$.
\end{proof}
\begin{corollary}
\label{cor:root}
	Let $X$ be a nonnegative optional semimartingale.
	If $X^p$ is an optional semimartingale for some $p\in(0,1)$,
	then
	\[
	L_t^0(X)=0,\qquad t\geq 0.
	\]
\end{corollary}
\begin{proof}
	Set $U=X^p$. Since $X=U^{1/p}$ and $1/p>1$, the result
	follows from Corollary~\ref{cor:power} with $q=1/p$.
\end{proof}

\begin{corollary}
\label{cor:convex}
	Fix $\lambda\in[0,1]$. Let $X$ and $Y$ be two nonnegative optional semimartingales
	and let $\varphi:[0,\infty)\to[0,\infty)$ be a convex
	function such that $\varphi(0)=0$ and $\varphi(x)>0$
	for all $x>0$. Assume that $\varphi(X)$, $\varphi(Y)$
	and $\varphi(\lambda X+(1-\lambda)Y)$ are optional
semimartingales. Then
	\[
	L_t^0\bigl(\varphi(\lambda X+(1-\lambda)Y)\bigr)
	=
	L_t^0\bigl(\lambda\varphi(X)+(1-\lambda)\varphi(Y)\bigr),
	\qquad t\geq 0.
	\]
\end{corollary}
\begin{proof}
The endpoint cases are immediate. Let $0<\lambda<1$.
Since $\varphi$ is nonnegative and convex with $\varphi(0)=0$,
its right derivative at zero exists and is finite.
 In particular, $\varphi$ is continuous at zero and hence on
$[0,\infty)$. Since it vanishes only at zero,
$\varphi(X)_-=\varphi(X_-)$ and similarly for $Y$.
By Theorem~\ref{thm:sum}, Remark~\ref{rem:hom} and
Corollary~\ref{cor:transformation},
	\begin{align*}
		&L_t^0(\lambda\varphi(X)+(1-\lambda)\varphi(Y))\\
		&=\lambda\int_0^t\mathbf{1}_{\{Y_{s-}=0\}}\,dL_s^0(\varphi(X))
		+(1-\lambda)\int_0^t\mathbf{1}_{\{X_{s-}=0\}}\,dL_s^0(\varphi(Y))\\
		&=\varphi'_+(0)\left(
		\lambda\int_0^t\mathbf{1}_{\{Y_{s-}=0\}}\,dL_s^0(X)
		+(1-\lambda)\int_0^t\mathbf{1}_{\{X_{s-}=0\}}\,dL_s^0(Y)
		\right)\\
		&=\varphi'_+(0)L_t^0(\lambda X+(1-\lambda)Y)\\
		&=L_t^0(\varphi(\lambda X+(1-\lambda)Y)).
	\end{align*}
\end{proof}

\begin{corollary}
\label{cor:singular}
	Let $X$ and $Y$ be two nonnegative optional semimartingales.
	Assume that $(X+Y)^p$ is an optional semimartingale for some
	$p\in(0,1)$. Then
	\[
	\mathbf{1}_{\{Y_{s-}=0\}}\,dL_s^0(X)
	=\mathbf{1}_{\{X_{s-}=0\}}\,dL_s^0(Y)=0.
	\]
	In particular, the measures $dL^0(X)$ and $dL^0(Y)$ are
	mutually singular.
\end{corollary}
\begin{proof}
	By Corollary~\ref{cor:root} applied to $X+Y$ and the local time formula
	for the sum of two nonnegative optional semimartingales,
	we have
	\[
	\begin{aligned}
		0=L_t^0(X+Y)
		&=\int_0^t \mathbf{1}_{\{Y_{s-}=0\}}\,dL_s^0(X)\\
		&\quad+\int_0^t \mathbf{1}_{\{X_{s-}=0\}}\,dL_s^0(Y).
	\end{aligned}
	\]
	Since both integrals are nonnegative, they vanish identically.
	Finally, $dL^0(X)$ and $dL^0(Y)$ are carried by the disjoint
	sets $\{X_-=0,\,Y_->0\}$ and $\{Y_-=0,\,X_->0\}$,
	respectively, which proves the mutual singularity.
\end{proof}

\end{document}